\documentclass[11pt,reqno]{amsart}
\usepackage[utf8]{inputenc}

\usepackage{geometry}
\usepackage{textpos}
\usepackage{array,booktabs,graphicx,multirow,paralist,quiver,subfig,verbatim}
\usepackage{enumitem}

\usepackage[hidelinks]{hyperref}
\usepackage{amsfonts,amsmath,amssymb,amsthm,bm,longtable,mathrsfs,multirow,relsize,tikz,tikz-cd,cleveref}
\theoremstyle{definition}
\newtheorem{thm}{Theorem}[section]
\newtheorem{cor}[thm]{Corollary}

\newtheorem{lem}[thm]{Lemma}
\newtheorem{prp}[thm]{Proposition}

\newtheorem{rmk}[thm]{Remark}

\numberwithin{equation}{section}
\crefname{thm}{theorem}{theorems}
\crefname{cor}{corollary}{corollaries}
\crefname{lem}{lemma}{lemmata}
\crefname{prp}{proposition}{propositions}
\crefname{cnj}{conjecture}{conjectures}

\newcolumntype{C}{>{$}c<{$}}
\newcolumntype{L}{>{$}l<{$}}

\newcommand{\C}{\mathbb{C}}

\newcommand{\N}{\mathbb{N}}

\newcommand{\R}{\mathbb{R}}
\newcommand{\Z}{\mathbb{Z}}

\newcommand{\mc}{\mathcal}

\newcommand{\pb}[1]{\left\langle{#1}\right\rangle_N}

\newcommand{\rb}[1]{\left({#1}\right)}
\newcommand{\vb}[1]{\left| {#1} \right|}
\newcommand{\bB}{\begin{Bmatrix}}
\newcommand{\eB}{\end{Bmatrix}}
\newcommand{\bb}{\begin{bmatrix}}
\newcommand{\eb}{\end{bmatrix}}
\newcommand{\bp}{\begin{pmatrix}}
\newcommand{\ep}{\end{pmatrix}}
\newcommand{\bsm}{\left(\begin{smallmatrix}}
\newcommand{\esm}{\end{smallmatrix}\right)}
\newcommand{\bv}{\begin{vmatrix}}
\newcommand{\ev}{\end{vmatrix}}

\newcommand{\bs}{\backslash}

\newcommand{\im}{\operatorname{Im}}

\newcommand{\ol}[1]{\overline{#1}}

\newcommand{\re}{\operatorname{Re}}

\newcommand{\SL}{\operatorname{SL}}
\newcommand{\SO}{\operatorname{SO}}

\newcommand{\supp}{\operatorname{supp}}

\newcommand{\ba}{\[\begin{aligned}} 
\newcommand{\ea}{\end{aligned}\]} 
\newcommand{\bd}{\begin{tikzcd}} 
\newcommand{\ed}{\end{tikzcd}} 
\newcommand{\bdd}{\begin{center}\begin{tikzcd}} 
\newcommand{\edd}{\end{tikzcd}\end{center}} 
\newcommand{\bdp}{\begin{center}\begin{tikzpicture}} 
\newcommand{\edp}{\end{tikzpicture}\end{center}} 
\newcommand{\bi}{\begin{itemize}} 
\newcommand{\ei}{\end{itemize}} 
\newcommand{\bea}{\begin{enumerate}[label=(\alph*)]} 
\newcommand{\ben}{\begin{enumerate}[label=(\arabic*)]} 
\newcommand{\ber}{\begin{enumerate}[label=(\roman*)]} 
\newcommand{\beani}{\begin{enumerate}[label=(\alph*), wide, labelwidth=!, labelindent=0pt]} 
\newcommand{\benni}{\begin{enumerate}[label=(\arabic*), wide, labelwidth=!, labelindent=0pt]} 
\newcommand{\berni}{\begin{enumerate}[label=(\roman*), wide, labelwidth=!, labelindent=0pt]} 
\newcommand{\ee}{\end{enumerate}} 

\def\house#1{{%
    \setbox0=\hbox{$#1$}
    \vrule height \dimexpr\ht0+1.4pt width .4pt depth \dp0\relax
    \vrule height \dimexpr\ht0+1.4pt width \dimexpr\wd0+2pt depth \dimexpr-\ht0-1pt\relax
    \llap{$#1$\kern1pt}
    \vrule height \dimexpr\ht0+1.4pt width .4pt depth \dp0\relax
}}

\usepackage[tt=false]{libertine} 
\usepackage[libertine]{newtxmath}

\newcommand{\KL}{\mathcal{KL}}
\newcommand{\lz}{\left(}
\newcommand{\pz}{\right)}
\newcommand{\bfrac}[2]{\lz\frac{#1}{#2}\pz}

\renewcommand{\d}{{\rm d}}

\title[A Kuznetsov-type formula and low-lying zeros of Maa\ss{} form $L$-functions]{A Kuznetsov-type formula and applications to low-lying zeros \\
of Maa\ss{} form $L$-functions}
\author{Martin \v Cech, Lucile Devin, Daniel Fiorilli, Siu Hang Man and Anders S\"odergren}

\address{Charles University, Faculty of Mathematics and Physics, Department of Mathematical Analysis,\newline 
\rule[0ex]{0ex}{0ex}\hspace{10pt} Sokolovsk\'{a} 83, 18600 Praha 8, Czech Republic}
\email{martin.cech@matfyz.cuni.cz}
\address{Univ. Littoral C\^ote d'Opale, UR 2597
	LMPA, Laboratoire de Math\'ematiques Pures et Appliqu\'ees \newline
	\rule[0ex]{0ex}{0ex}\hspace{10pt} Joseph Liouville,
	F-62100 Calais, France \newline \indent
    CNRS -- Université de Montréal CRM – CNRS}
\email{lucile.devin@univ-littoral.fr}
\address{CNRS, Universit\'e Paris-Saclay, Laboratoire de math\'ematiques d'Orsay, 91405, Orsay, France}
\email{daniel.fiorilli@cnrs.fr}
\address{Charles University, Faculty of Mathematics and Physics, Department of Algebra, Sokolovsk\'{a} 83,\newline 
\rule[0ex]{0ex}{0ex}\hspace{10pt} 18600 Praha 8, Czech Republic}
\email{siu-hang.man@matfyz.cuni.cz}
\address{Department of Mathematical Sciences, Chalmers University of Technology and University of\newline
\rule[0ex]{0ex}{0ex}\hspace{10pt} Gothenburg, SE-412 96 Gothenburg, Sweden}
\email{andesod@chalmers.se} 

\date{} 
         
\begin{document}

\begin{abstract}
We study a suitably weighted one-level density of low-lying zeros in the family of Maa\ss{} form $L$-functions of prime level~$N$ tending to infinity.
In this paper, we extend the admissible support $(-\frac{15}8,\frac{15}8)$ of \v Cech--Devin--Fiorilli--Matom\"aki--S\"odergren to $(-2,2)$. The main technical tool needed in this work is a flexible variant of the Kuznetsov trace formula which can be used to essentially trivialize the contribution of the prime sum to the one-level density.
\end{abstract}

\maketitle

\section{Introduction and statement of results}

A very influential direction of analytic number theory over the past 25 years has been the investigation of the Katz--Sarnak density conjectures \cite{KS,SST}. The conjectures state that the vertical distribution of low-lying zeros in natural families of $L$-functions is determined by the distribution of eigenvalues close to $1$ of random matrices from one of the compact Lie groups $\mathrm{U}(N)$, $\mathrm{O}(N)$, $\mathrm{SO}(2N)$, $\mathrm{SO}(2N+1)$ and $\mathrm{USp}(2N)$. A seminal contribution to this topic is the work by Iwaniec--Luo--Sarnak \cite{ILS}, proving results towards the density conjectures for several natural families of $L$-functions attached to holomorphic modular forms. This work has been extended and refined in many directions; see, for example, \cite{You,MM,RR,AM,AAILMZ,ST,LQ,Les21,MT,DFS2,BCL}.

The goal of the present paper is to continue the work in \cite{CDFMS25pLL} and extend the admissible support from $(-\frac{15}8,\frac{15}8)$ to $(-2,2)$ for families of Maa\ss{} form $L$-functions in the prime level aspect. We note that the very recent proof of the Riemann Hypothesis for Dirichlet $L$-functions by Alp\"oge--Claude announced in  \cite{Alpoge2026} implies that our main result already follows from \cite[Theorem 1.3]{CDFMS25pLL} which assumes the Grand Density Conjecture. However, the proof of our Theorem \ref{thm:main} uses a very different approach which circumvents the need for an involved treatment of the Kloosterman sums appearing in the contribution from the prime sum. We believe that the new tools introduced here are of independent interest. 

In order to state our main theorem, we need to introduce some notation. Fix $c>0$ and let $\omega$ be a non-trivial, even, holomorphic function in the horizontal strip $\{t\in\C: |\im(t)| < c\}$. Assume that for some $\delta>0$, the weight $\omega$ satisfies the decay condition \begin{equation}\label{eq:introconditions}
    |\omega(u+iv)| \ll \exp\lz -|u|\lz\frac{\pi}{2}+\delta\pz\pz, \qquad \text{as $|u|\rightarrow\infty$, uniformly for $|v|< c$.}
    \end{equation}
A natural example satisfying these conditions for any $c>0$ is the Gaussian $\omega(t) = \exp(-t^2)$. Another interesting choice for the test function is $\omega(t) = \exp(-\cosh(c_0t))$, for some $0\ne c_0 \in \R$; it satisfies the conditions above for $c< \frac{\pi}{2|c_0|}$. 

Let $N$ be prime, and let $B^*(N)$ be a basis of Hecke--Maaß newforms of $\Gamma_0(N)$, normalized so that the first Fourier coefficient equals~$1$. For $f\in B^*(N)$, we denote the $n$th Hecke eigenvalue by $\lambda_f(n)$ and the eigenvalue of the hyperbolic Laplacian by $\frac14+t_f^2$. We let
\[
\Omega(\omega,N) := \sum_{f\in B^*(N)} \frac{|\omega(t_f)|^2 }{\lVert f\rVert_N^2}
\]
denote the total weight for the family $B^*(N)$, where we recall that the Petersson norm is induced from the inner product
$$\langle f,g \rangle_N := \int_{\Gamma_0(N) \backslash \mathbb H} f(x+iy) \overline{g(x+iy)}\frac{\d x \d y }{y^2}.  $$
We further recall that the norms $\lVert f\rVert_N^2$ satisfy
\[
N^{1-\varepsilon} \ll_{t_f,\varepsilon} \lVert f\rVert_N^2 \ll_{t_f,\varepsilon} N^{1+\varepsilon}
\]
(see \cite{Iw1} and \cite{GHL}) and note that an application of the Kuznetsov formula shows that $\Omega(\omega,N)$ has asymptotically constant size (see Remark \ref{rmk:total-mass}).

Next, the $L$-function of a newform $f\in B^*(N)$ is given by 
\begin{align}\label{Eq L-function}
L(s,f)=\sum_{n=1}^{\infty}\frac{\lambda_f(n)}{n^{s}}=\prod_p \Big(1-\frac{\lambda_f(p)}{p^s} + \frac{1}{p^{2s}}\Big)^{-1}, \qquad \Re(s)>1,
\end{align}
and it extends to an entire function of $s$. We also let $\phi :\mathbb R \rightarrow \mathbb R$ be an even Schwartz test function whose Fourier transform has compact support and note that we may holomorphically extend $\phi$ to $\mathbb C$
(see, e.g., \cite[Section 19.1]{Rud}). Then, we define the weighted one-level density
\[
\mathcal D^*(\phi, \omega; N) := \frac{1}{\Omega(\omega,N)} \sum_{f\in B^*(N)} \frac{\lvert\omega(t_f)\rvert^2}{\lVert f\rVert_N^2} \sum_{\gamma_f} \phi\rb{\gamma_f \frac{\log N}{2\pi}},
\]
where $\frac12+i\gamma_f$ runs through the non-trivial zeros of $L(s,f)$. We remark that $\gamma_f$ is not assumed to be real. 

We are now ready to state our main theorem.

\begin{thm}\label{thm:main}
Let  $\omega$ be a non-trivial, even, entire function which for some $\delta>0$ satisfies the decay condition \begin{equation*}
    |\omega(u+iv)| \ll_c \exp\lz -|u|\lz\frac{\pi}2+\delta\pz\pz, \qquad \text{as $|u|\rightarrow\infty$, uniformly for $|v|< c$ for every $c>0$.}
    \end{equation*}
Then, for any even Schwartz function $\phi$ with $\supp \widehat \phi \subset (-2,2)$ and for $N$ running through the set of prime numbers, we have 
\[
\mathcal D^*(\phi, \omega; N) =  \widehat \phi(0) + \frac{\phi(0)}2 + O\rb{\frac 1{\log N}}.
\]
\end{thm}

We believe that extending the admissible support in Theorem \ref{thm:main} would require substantial new ideas; cf.\ the analogous situation for holomorphic forms in \cite{ILS}. Nevertheless, the techniques of \cite{BCL} might also be applicable in the Maa\ss{} form context and could possibly significantly extend the admissible support when averaging over the level. 

Theorem \ref{thm:main} is an immediate consequence of the following more precise result.  

\begin{thm}\label{thm:technical}
    Assume that for some $c>\frac14$ and $\delta>0$, the weight function $\omega$ satisfies the following conditions:
    \begin{enumerate}
        \item $\omega$ is non-trivial, even and holomorphic in the strip $\{ t\in\C: \im(t)< c\}$.
        \item Uniformly for $|v|< c$ and as $|u|\rightarrow\infty$, we have the bound
        $$|\omega(u+iv)|\ll \exp\lz -|u|\lz \frac\pi 2+\delta\pz\pz.$$
    \end{enumerate}
    Then, for any even Schwartz test function $\phi$ with $\supp \widehat \phi\subset \big(-2+\tfrac1{1+2c},2-\tfrac{1}{1+2c}\big)$ and for $N$ running through the set of prime numbers, we have
    $$
    \mathcal D^*(\phi,\omega;N)=\widehat\phi(0)+\frac{\phi(0)}{2}+O\bfrac{1}{\log N}.
    $$
\end{thm}

We end the introduction with a discussion of the main steps in the proof of Theorem \ref{thm:technical}. In Section \ref{sec:Kuznetsov}, we prove a Kuznetsov-type formula which will be central in our analysis. We recall from \cite[Chapter 16]{IK} that a standard derivation of the classical Kuznetsov formula is by computing the Petersson inner product of two Poincaré series generated by the function $g_{\nu}(z) = y^{1/2+i\nu} e^{2\pi iz}$, where $z = x+iy \in \mathbb{H}$ and $\nu \in \mathbb{R}$. In our Kuznetsov-type formula, we use instead the Poincaré series generated by the test function $g(z) = y^{1/2}q(y) e^{2\pi ix}$, where $q(y)$ is a test function which decays as $y\to 0$. A consequence of this choice is that the integral transform $\mathcal J(x)$ on the geometric side of the resulting Kuznetsov-type formula exhibits faster decay as $x\to 0$, compared to the linear decay in the classical formula. This improved decay is the key to extending the admissible support of $\widehat{\phi}$ beyond \cite{AAILMZ,CDFMS25pLL}.

Interestingly, while this variant of the Kuznetsov formula is seldom discussed in the literature, the use of test functions $g$ with fast decay towards the origin is quite common for higher rank automorphic forms, see \cite{Blo13AK,GK12GK,CLM25pEV}. The use of such test functions bypasses some of the technical difficulties in obtaining a faithful analog of the Kuznetsov formula for higher rank automorphic forms, cf. \cite{But16SK,But19AK,But22AK}.

In Section \ref{sec:one-level}, we use the explicit formula and the Kuznetsov-type formula to express the one-level density in terms of the expected main terms and a prime sum. We then apply the Weil bounds for Kloosterman sums to show that sufficient decay of the integral transform $\mathcal{J}$ will trivialize the contribution of the prime sum.
Section \ref{sec:decay} is devoted to technical results investigating the connection between the integral transform $\mathcal J$ and the weights appearing in the Kuznetsov formula. In particular, we apply Kontorovich--Lebedev theory in order to obtain a wide class of admissible weight functions $\omega$ in Theorem~\ref{thm:technical}. We finish the proofs of the main theorems in Section \ref{sec:proofs}.

\section*{Acknowledgments}

The authors would like to thank Didier Lesesvre for enlightening discussions. Work on this paper happened while the second and fourth authors were visiting the Centre de Recherches Mathématiques in Montréal during the thematic semester \emph{Universal Statistics in Number Theory}; while the first, second and third authors were visiting the Bernoulli Center during the thematic month \emph{Fouvry73}; and while the second, third and fifth authors were visiting the Université du Littoral Côte d'Opale and Institut Henri Poincaré. We thank these institutions for providing excellent working conditions. 

The first author was supported by the Charles University programme PRIMUS/25/SCI/017. The fourth author was supported by the Charles University programme PRIMUS/25/SCI/008. The fifth author was supported by the grant 2021-04605 from the Swedish Research Council.

\section*{AI statement}

The authors did not use AI for any mathematical work or any part of the writing of this paper.

\section{A Kuznetsov-type formula}\label{sec:Kuznetsov}

In previous work~\cite{CDFMS25pLL}, it has been observed that the standard Kuznetsov formula can yield a density theorem with support $(-\frac{15}8 , \frac{15}8)$. In order to push this support further, we establish a modified Kuznetsov formula which is suitable for our purposes.

We shall identify the upper half-plane $\mathbb{H}$ with $\SL_2(\R) / \SO_2(\R)$ via the map 
\[
z = x+iy \mapsto \rb{\begin{smallmatrix} y^{1/2} & xy^{-1/2}\\ 0 & y^{-1/2}\end{smallmatrix}}.
\]
Let $N\in\N$. We write 
\[\Gamma_0(N) = \big\{\rb{\begin{smallmatrix} a & b\\ c & d\end{smallmatrix}} \in \SL_2(\Z) \;|\; c\equiv 0\bmod{N}\big\},
\]
and $\Gamma_\infty = \{\pm\rb{\begin{smallmatrix} 1 & x\\ 0 & 1 \end{smallmatrix}} \in \SL_2(\Z)\}$.

Let $a>0$ and let $q: \R^+ \to \C$ be a non-trivial smooth function satisfying
\begin{equation}\label{eq:qbounds}
       \begin{aligned} 
        &|q(y)|\ll_a y^a, \qquad \text{for } 0< y <1, \\
   &|q(y)|\ll y^{-2}, \qquad \text{for } y\ge 1.
    \end{aligned}  
\end{equation}
For $z = x+iy \in \mathbb{H}$, we put
\[
g(z) :=  \sqrt{y} q(y) e^{2\pi ix}.
\]
Then, for $m\in\N$, we define a Poincaré series $P_m(z)$ associated to the function $g$,
\[
P_m(z) := \sum_{\gamma \in \Gamma_\infty \bs \Gamma_0(N)} g(m\gamma z),
\]
where $\Gamma_0(N)$ acts on $\mathbb{H}$ via Möbius transformations.

To obtain the Kuznetsov pre-trace formula, we consider the inner product of two Poincaré series. By Parseval's theorem, we have
\begin{align}\label{eq:parseval}
\pb{P_m,P_n} = \sum_{f\in B(N)} \frac{\ol{\pb{f, P_m} } \pb{f, P_n}}{\lVert f\rVert_N^2} + \frac{1}{4\pi} \sum_{\varrho}\int_{\R} \ol{\pb{E_\varrho(\cdot,\tfrac 12+ir), P_m}} \pb{E_\varrho(\cdot,\tfrac 12+ir), P_n} \d r,
\end{align}
where $B(N)\supset B^*(N)$ is an orthogonal basis of Hecke--Maaß cusp forms for $\Gamma_0(N)$, the sum over $\varrho$ runs over inequivalent cusps of $\Gamma_0(N)$ and $E_\varrho(z,s)$ is the normalized Eisenstein series associated with the cusp $\varrho$ (see, e.g., \cite[Theorem 15.5]{IK}). Note that $\Gamma_0(N)$ has two inequivalent cusps which we represent by $\infty$ and $1$, respectively.

Recall that the Fourier expansion of a Hecke--Maaß cusp form is given by
\[
f(z) = \sqrt{y} \sum_{n\ne 0} \rho_f(n) K_{it_f}(2\pi|n|y) e^{2\pi inx},
\]
where $K_\nu(x)$ is the $K$-Bessel function. Using the Fourier expansion of $f$, we compute
\[
\pb{f, P_m} = \sqrt{m} \rho_f(m)\overline{\omega_q(t_f)},
\]
where
\begin{equation}\label{eq:omega_q}
    \omega_q(t) := \int_0^\infty q(y) K_{it}(2\pi y) \frac{\d y}y
\end{equation} is the Kontorovich--Lebedev transform of $q$. Note that this integral converges given the assumptions~\eqref{eq:qbounds}.
Similarly, for the continuous spectrum, if we write the Fourier expansion at infinity of the Eisenstein series $E_\varrho(z,\tfrac 12+ir)$ as
\[
E_\varrho(z,\tfrac 12+ir) = \tau_{\varrho}y^{\frac12 + i r} + \tau_{\varrho}'y^{\frac12 - ir} + \sqrt{y} \sum_{n\ne 0} \tau_\varrho(n,r) K_{ir}(2\pi|n|y) e^{2\pi inx},
\]
then we have
\[
\pb{E_\varrho(\cdot,\tfrac 12+ir), P_m} = \sqrt{m} \tau_\varrho(m,r) \overline{\omega_q(r)}.
\]

Next, we evaluate the contribution from the Eisenstein series to \eqref{eq:parseval} for $m,n\in\N$ with $(mn,N)=1$. The Fourier coefficients $\tau_\varrho(m,r)$ of the  Eisenstein series $E_\varrho$ are given as follows (see \cite[(5.34)]{KL13KT}):
\begin{align*}
\tau_{\infty}(m,t) &= \frac{1}{\sqrt{N}} \frac{2\pi^{1/2+it}}{\Gamma(\frac 12+it) \zeta_N(1+2it)} |m|^{it} \sigma_{-2it}(m),\\
\tau_{1}(m,t) &= -\frac{2\pi^{1/2+it}}{\Gamma(\frac 12+it) \zeta_N(1+2it) N^{1+2it}} |m|^{it}\sigma_{-2it}(m) 
\end{align*}
where $\zeta_N(s) = \prod_{p\nmid N} (1-p^{-s})^{-1}$ and $\sigma_s(n) = \sum_{d\mid n} d^s$. We conclude that
\begin{multline}
\frac{1}{4\pi} \sum_{\varrho}\int_{\R} \ol{\pb{E_\varrho(\cdot,\tfrac 12+ir), P_m}} \pb{E_\varrho(\cdot,\tfrac 12+ir), P_n} \d r
=\frac {\sqrt{mn}}{4\pi} \sum_{\varrho \in \{\infty,1\}} \int_\R \ol{\tau_\varrho(m,r)} \tau_\varrho(n,r) |\omega_q(r)|^2 \d r \\
= \frac {\sqrt{mn}}N \rb{1+\frac 1N} \int_\R \frac{|n/m|^{ir} \sigma_{2ir}(m) \sigma_{-2ir}(n)}{|\Gamma(\frac 12+ir)|^2 |\zeta_N(1+2ir)|^2} |\omega_q(r)|^2 \d r.
\end{multline}

To obtain the geometric side, we compute the inner product by first unfolding
$$
\pb{P_m,P_n} = \int_0^\infty \int_0^1 P_m(z) \ol{g(nz)} dx \frac{\d y}{y^2} = \sum_{\gamma \in \Gamma_\infty \backslash \Gamma_0(N) }  \int_0^\infty \int_0^1 g(m \gamma z) \ol{g(nz)} dx \frac{\d y}{y^2} .
$$
Now, we use the parametrization~\cite[(14.14)]{IK} of the cosets in $\Gamma_\infty \backslash \Gamma_0(N)$. For the trivial coset represented by the identity matrix, we use the definition of $g$ to obtain the contribution 
$$\delta_{m=n}\sqrt{mn}\int_0^\infty |q(y)|^2 \frac{\d y}y.$$ As for the non-trivial coset with representative $$ \gamma = \Big( \begin{matrix} a & b\\ c & d\end{matrix}\Big) \Big( \begin{matrix} 1 & k\\ 0 & 1\end{matrix}\Big)$$
where $c >0$, we write  
$$ \gamma z = \frac ac - \frac 1{c^2 (z+k+\frac dc)}.  $$
With this notation and recalling the definition of $g$,  
$$g(m \gamma z)  = e^{2\pi i \frac ac} g\rb{\frac{m(-x+iy)}{c^2(x^2+y^2)}} , $$
where we have used the change of variables $ x+k+\frac dc \mapsto x$. Note that this change of variables transforms the factor $\ol{g(nz)}$ to $$e^{-2\pi i \frac dc}\ol{g(n(x+iy))}.$$ Note also that $ 1 = ad-bc \equiv ad \bmod c $, that is, $a$ and $d$ are inverses modulo $c$.
Collecting the trivial and non-trivial contributions, we obtain the following expression for $ \pb{P_m,P_n} $:
\begin{align*}
 \sqrt{mn} \rb{\delta_{m=n} \int_0^\infty |q(y)|^2 \frac{\d y}y + \sum_{c \equiv 0\bmod{N}} \frac{S(m,n;c)}{\sqrt{mn}} \int_0^\infty \int_{\mathbb R} g\rb{\frac{m(-x+iy)}{c^2(x^2+y^2)}} \ol{g(n(x+iy))}  \d x    \frac{\d y}{y^2}}.
\end{align*}

Next, we rewrite the double integral on the right-hand side. A change of variables $x\mapsto xy$ gives
\[
\frac{1}{c} \int_0^\infty \int_\R q\rb{\frac{m}{c^2y(x^2+1)}} \ol{q(ny)}  e\rb{-\frac{mx}{c^2y(x^2+1)} - nxy} \frac{\d x}{\sqrt{x^2+1}} \frac{\d y}y.
\]
Moreover, writing $y \mapsto \sqrt{m}y/c\sqrt{n}$ gives
\[
\frac{1}{c}\int_0^\infty \int_\R  q\rb{\frac{\sqrt{mn}}c \frac{1}{y(x^2+1)}} \ol{q\rb{\frac{\sqrt{mn}}c y}} e\rb{-\frac{\sqrt{mn}}c \frac{x}{y(x^2+1)} - \frac{\sqrt{mn}}c xy} \frac{\d x}{\sqrt{x^2+1}}\frac{\d y}y.
\]
Hence, if we write
\begin{equation}\label{eq:J_q}
\mathcal J_q(u) := \int_0^\infty \int_\R  q\rb{\frac{u}{y(x^2+1)}} \ol{q(uy)} e\rb{-\frac{ux}{y(x^2+1)} - uxy} \frac{\d x}{\sqrt{x^2+1}} \frac{\d y}y,
\end{equation}
then we have
\[
\pb{P_m,P_n} = \sqrt{mn} \rb{\delta_{m=n} \int_0^\infty |q(y)|^2 \frac{\d y}y + \sum_{c\equiv 0\bmod{N}} \frac{S(m,n;c)}c \mathcal J_q\rb{\frac{\sqrt{mn}}c}}.
\]

We thus have established the following version of Kuznetsov's formula.
\begin{prp}\label{prop:kuznetsov}
Let $N$ be a prime, and $m,n\in\N$ such that $(mn,N)=1$. 
Let $q: \R^+ \to \C$ be a non-trivial smooth function satisfying the bounds~\eqref{eq:qbounds}
    and let $\omega_q$ and $\mathcal{J}_q$ be defined by~\eqref{eq:omega_q} and \eqref{eq:J_q} respectively.
Then we have
\begin{multline}\label{eq:crude_KTF}
\sum_{f \in B(N)} \frac{\ol{\rho_f(m)}\rho_f(n)}{\lVert f\rVert_N^2} |\omega_q(t_f)|^2 + \frac 1N \rb{1+\frac 1N} \int_\R \frac{|n/m|^{ir} \sigma_{2ir}(m) \sigma_{-2ir}(n)}{|\Gamma(\frac 12+ir)|^2 |\zeta_N(1+2ir)|^2} |\omega_q(r)|^2 \d r\\
= \delta_{m=n} \int_0^\infty |q(y)|^2 \frac{\d y}y + \sum_{c\equiv 0\bmod{N}} \frac{S(m,n;c)}c \mathcal J_q\rb{\frac{\sqrt{mn}}c},
\end{multline}
where $\zeta_N(s) = \prod_{p\nmid N} (1-p^{-s})^{-1}$ and $\sigma_s(n) = \sum_{d\mid n} d^s$. 
\end{prp}

In the next section, we will need a formula like the one in Proposition \ref{prop:kuznetsov} where the sum over $B(N)$ is replaced by a sum over the newforms in $B^*(N)$. We obtain the next formula by working with a specific basis $B(N)$ which is well-suited for computations.

\begin{cor}\label{cor:Kuznetsov}
 Let $N$ be a prime, and $m,n\in\N$ such that $(mn,N)=1$. 
Let $q: \R^+ \to \C$ be a non-trivial smooth function satisfying the bounds~\eqref{eq:qbounds}
    and let $\omega_q$ and $\mathcal{J}_q$ be defined by~\eqref{eq:omega_q} and \eqref{eq:J_q} respectively.
Then we have   
\begin{multline*}
\sum_{f \in B^*(N)} \frac{\ol{\rho_f(m)}\rho_f(n)}{\lVert f\rVert_N^2} |\omega_q(t_f)|^2
=\sum_{f \in B(N)} \frac{\ol{\rho_f(m)}\rho_f(n)}{\lVert f\rVert_N^2} |\omega_q(t_f)|^2
\\-\sum_{f \in B(1)} \frac{N+1}{(N+1)^2-N(\lambda_f(N))^2} \frac{\ol{\rho_f(m)}\rho_f(n)}{\lVert f\rVert_1^2} |\omega_q(t_f)|^2.
\end{multline*}
\end{cor}

\begin{proof}
In order to make a specific choice of the basis $B(N)$ satisfying $B^*(N)\subset B(N)$ (see~\cite[Proposition 2.6]{ILS}), we use the decomposition
$$\bigoplus_{LM=N}\bigoplus_{f\in B^*(M)}\text{span}\{f_{|\ell } : \ell\mid L \}$$
of the space of Maa{\ss} forms of level $N$, where $f_{|\ell }(z):=f(\ell z)$ (see, e.g., \cite[Theorem 4.6]{Str}) and apply the Gram-Schmidt process. Hence, for each $f \in B(1)=B^*(1)$, we construct $f_N$ in $\text{span}\{f_{|1 }, f_{|N} \}$ orthogonal to $f_{|1}= f$ and satisfying $\lVert f_N \rVert_N = \lVert f \rVert_N$. Explicitly, we write
$$
f_N=\mu_f f + \nu_f f_{|N}.
$$
Moreover, assuming that $(n,N)=1$, we recall that the $n$-th Hecke operator as well as the hyperbolic Laplacian commutes with the operator $f\mapsto f_{|N}$ and conclude that  
\begin{align*}
\lambda_{f_N}(n)=\lambda_{f}(n)\qquad\text{and}\qquad t_{f_N}=t_f.
\end{align*}
In particular, $ \omega_{q}(t_{f_N}) = \omega_q(t_f)$ and $B(N) := B^{*}(N) \cup \bigcup\limits_{f \in B^{*}(1)}\lbrace f,f_{N} \rbrace$ is our desired orthogonal basis of Hecke--Maaß forms. Observing that $\lVert f_N \rVert_N^2 = \lVert f \rVert_N^2 = (N+1)\lVert f \rVert_1^2 $ and $\rho_{f_{|N}}(n)=0$ for $(n,N)=1$, we get
\begin{align*}
\sum_{f \in B(N)} \frac{\ol{\rho_f(m)}\rho_f(n)}{\lVert f\rVert_N^2} |\omega_q(t_f)|^2
=\sum_{f \in B^*(N)} \frac{\ol{\rho_f(m)}\rho_f(n)}{\lVert f\rVert_N^2} |\omega_q(t_f)|^2
+\sum_{f \in B(1)} (1+|\mu_f|^2)\frac{\ol{\rho_f(m)}\rho_f(n)}{(N+1)\lVert f\rVert_1^2} |\omega_q(t_f)|^2.
\end{align*}
Finally, by \cite[(2.44)]{ILS} (with $d=N$ and $\ell=1$) 
$$
1+|\mu_f|^2=1+\frac{N(\lambda_f(N))^2}{(N+1)^2-N(\lambda_f(N))^2}
=\frac{(N+1)^2}{(N+1)^2-N(\lambda_f(N))^2},
$$
which concludes the proof.
\end{proof}

\begin{rmk}\label{rmk:coeff-sieve}
By the Kim--Sarnak bound $|\lambda_f(N)|\leq 2N^{\frac7{64}}$ (see \cite{KiS}), we immediately obtain the bound
$$
\frac{N+1}{(N+1)^2-N(\lambda_f(N))^2} = O\left(\frac1N\right)
$$
for the coefficients in Corollary \ref{cor:Kuznetsov}.
\end{rmk}

\begin{rmk}\label{rmk:total-mass}
Assuming the bound $\mathcal J_q(u) \ll u^\alpha$ for $0<u<1$ and some $\alpha>\tfrac12$, we observe that the total mass $\Omega(\omega_q,N)$ is asymptotic to a positive constant depending on $q$. Indeed, using Corollary~\ref{cor:Kuznetsov} and Remark \ref{rmk:coeff-sieve}, we obtain 
\begin{align*}
\Omega(\omega_q,N)=\sum_{f \in B^*(N)} \frac{|\rho_f(1)|^2}{\lVert f\rVert_N^2} |\omega_q(t_f)|^2 
= \sum_{f \in B(N)} \frac{|\rho_f(1)|^2}{\lVert f\rVert_N^2} |\omega_q(t_f)|^2
+O\bigg(\frac1N \sum_{f \in B(1)} \frac{|\rho_f(1)|^2}{\lVert f\rVert_1^2} |\omega_q(t_f)|^2 \bigg).
\end{align*}
Next, we apply Proposition~\ref{prop:kuznetsov} to the sums in the right-hand side and bound the contribution from the continuous spectrum trivially. Finally, we use the Weil bound for Kloosterman sums and the assumed decay of $\mathcal J_q$ to obtain the asymptotic formula 
\begin{align}\label{eq:totalmass}
\Omega(\omega_q,N)=\int_0^\infty |q(y)|^2 \frac{\d y}y +O\Big(\frac1N\Big).   
\end{align}

\end{rmk}

\section{The one-level density}\label{sec:one-level}

For an even Schwartz test function $\phi$ whose Fourier transform has compact support, and a function  $\omega$ satisfying \eqref{eq:introconditions}, recall that the one-level density is defined by
$$\mathcal D^*(\phi,\omega;N) = \frac{1}{\Omega(\omega,N)}\sum_{f\in B^*(N)} \frac{|\omega(t_f)|^2}{\lVert f\rVert_N^2}\sum_{\gamma_f}\phi\lz \gamma_f\frac{\log N}{2\pi}\pz,$$ 
where 
$$\Omega(\omega,N) = \sum_{f\in B^*(N)} \frac{|\omega(t_f)|^2}{\lVert f\rVert_N^2}.$$
In this section, we consider the one-level density for $\omega = \omega_q$ (see \eqref{eq:omega_q}) with $q$ as in \eqref{eq:qbounds}. The goal is to prove Proposition \ref{prop:supportJ} which will be a major step towards the proof of Theorem~\ref{thm:technical}. To do so, we will first express the one-level density as a sum over prime powers using the explicit formula. Then, we apply Corollary \ref{cor:Kuznetsov} and bound the resulting terms by the Weil bound and the assumed decay of $\mathcal J_q$ to show an asymptotic formula for the one-level density provided $\supp \widehat \phi$ is suitably restricted.

\begin{prp}\label{prop:supportJ}
    Suppose $q:\R^+\rightarrow\C$ is a non-trivial smooth function satisfying \eqref{eq:qbounds} for some $a>0$. Moreover, assume that $\omega_q$ is a non-trivial, even, holomorphic function satisfying~\eqref{eq:introconditions} and that $\mathcal J_q(u) \ll u^\alpha$ for $0<u<1$ and some $\alpha=\alpha(a)>\tfrac12$. Then, for any even Schwartz test function $\phi$ with $\supp(\widehat \phi) \subset \lz -\sigma, \sigma\pz$, where $\sigma<2-\frac{1}{1+\alpha}$, and for $N$ running through the set of prime numbers, we have
    $$
    \mathcal D^*(\phi,\omega_q;N) = \widehat \phi(0) + \frac{\phi(0)}{2}+O\bfrac {1}{\log N}.
    $$
\end{prp}

\begin{proof}
Recall that for $f\in B^*(N)$, the explicit formula states that
\[
\sum_{\gamma_f} \phi\rb{\gamma_f \frac{\log N}{2\pi}} = \widehat\phi(0) + \frac{\phi(0)}2 - 2 \sum_{p,\nu} \frac{\lambda_f(p^\nu)}{p^{\nu/2}} \widehat\phi\rb{\frac{\nu\log p}{\log N}} \frac{\log p}{\log N} + O\rb{\frac{\log(|t_f|+2)}{\log N}}
\]
(see, e.g., \cite[Lemma 2.1]{CDFMS25pLL}). Thus, using the decay properties of $\omega_q$ and noting that $\lambda_f(N^\nu) = \lambda_f(N)^\nu$ and $\lambda_f(N) = \pm N^{-1/2}$ (see, e.g., \cite[Lemma 4.11]{Str}), we obtain
\begin{equation}\label{eq:newform_explicit}
\mathcal D^*(\phi, \omega_q; N) = \widehat \phi(0) + \frac{\phi(0)}2 - \frac{2}{\Omega(\omega_q,N)} \sum_{f\in B^*(N)} \frac{|\omega_q(t_f)|^2}{\lVert f\rVert_N^2} \sum_{\substack{p\nmid N\\ \nu\ge 1}} \frac{\lambda_f(p^\nu)}{p^{\nu/2}} \widehat\phi\rb{\frac{\nu\log p}{\log N}} \frac{\log p}{\log N} + O\rb{\frac 1{\log N}}.
\end{equation}
Following the argument in \cite[Lemma 2.5]{CDFMS25pLL}, for $\phi$ with $\supp(\widehat\phi)\subset (-2,2)$ we apply Corollary~\ref{cor:Kuznetsov} to add the contribution from oldforms to~\eqref{eq:newform_explicit}, then apply the Kuznetsov formula in Proposition~\ref{prop:kuznetsov}, and drop the continuous spectrum, all of this without affecting the error term in \eqref{eq:newform_explicit}, obtaining the formula
\begin{multline}\label{eq:OLDafterKuznetsov}
   \mathcal D^*(\phi, \omega_q; N) = \widehat \phi(0) + \frac{\phi(0)}2 \\
 - \frac{2}{\Omega(\omega_q,N)} \sum_{c\equiv 0\bmod{N}} c^{-1} \sum_{\substack{p\nmid N\\ \nu\geq1}} \frac{S(p^\nu,1;c)}{p^{\nu/2}} \widehat\phi\rb{\frac{\nu\log p}{\log N}} \mc J_q\rb{\frac{p^{\nu/2}}c} \frac{\log p}{\log N} + O\rb{\frac 1{\log N}}. 
\end{multline}
We note that the condition $\supp(\widehat\phi)\subset (-\sigma,\sigma)$ implies that the factor $\widehat\phi (\frac{\nu \log p}{\log N})$ truncates the $p$-sum at $p^\nu\le N^{\sigma}$. Hence, using Remark \ref{rmk:total-mass} together with the Weil bound for Kloosterman sums and our assumption on $\mathcal J_q$, the prime sum in \eqref{eq:OLDafterKuznetsov} is
    $$\begin{aligned}
    & \ll_\varepsilon \sum_{c\equiv 0\bmod N}c^{-1}\sum_{\substack{p\nmid N \\\nu\geq1 \\ p^{\nu}\leq N^{\sigma}}} \frac{c^{1/2+\varepsilon}}{p^{\nu/2}}\bfrac{p^{\nu/2}}{c}^\alpha \frac{\log p}{\log N}
    \\
    &\ll N^{\varepsilon-1/2-\alpha}\sum_{\substack{p\nmid N \\\nu\geq1 \\ p^{\nu}\leq N^{\sigma}}}p^{\nu(\alpha-1)/2}\ll N^{\varepsilon-1/2-\alpha+\sigma(\alpha+1)/2}.
    \end{aligned}
    $$
Finally, choosing $\sigma<2-\frac{1}{1+\alpha}$ so that the exponent above is negative makes this contribution $O\big(\frac 1{\log N}\big)$ as desired. 
\end{proof}

\section{Decay properties of $q$ and $\mathcal J_q$}\label{sec:decay}

Our goal in this section is to understand which test functions $\omega$ are admissible in the one-level density. In Section~\ref{sec:one-level}, the test function $\omega$ depends on an auxiliary function $q$, and its admissibility relies on the decay properties of the geometric transform $\mathcal J_q$ at $0$. 
We will achieve our goal in two steps: first, we express $q$ in terms of $\omega_q$ and determine decay properties of $q$ from analytic properties of $\omega_q$. Then, in the second step, we show that decay properties of $q$ also imply the desired decay of $\mathcal J_q$. 

\subsection{The test function $q$}

Recall that $q$ is a function satisfying the bounds in~\eqref{eq:qbounds}. For the first goal, i.e. to express $q$ in terms of $\omega_q$, we recall \eqref{eq:omega_q}, that $q$ and $\omega_q$  are related by the Kontorovich--Lebedev transform
$$
\omega_q(t) = \KL [q](t) = \int_0^\infty q\bfrac{y}{2\pi}K_{it}(y) \frac{\d y}{y}.
$$
It follows from the properties of $q$ together with the conditions in \cite[p. 80, lines 6-10]{YaLu94} that we can write $q$ in terms of $\omega_q(t)$ using the inverse Kontorovich--Lebedev transform:
$$
q(y) = (\KL)^{-1}[\omega_q](y) = \frac{2}{\pi^2}\int_0^\infty \omega_q(t) K_{it}(2\pi y)\sinh(\pi t) t \d t.
$$
In the following, we consider a smooth function $\omega$ satisfying~\eqref{eq:introconditions} for some $\delta >0$. In this setting, \cite[p.  442]{Gom92} implies that if we write $q = (\KL)^{-1}[\omega]$ then $  \omega = \omega_q$ (see also \cite[Theorem 1.3]{GK12LW}). Hence, we will find it convenient to formulate the results of this section in terms of $\omega$ instead of $q$.

Writing the $K$-Bessel function as a Mellin inverse (see \cite[17.43(18)]{GR07TI}), we have
$$
K_{it}(y) = \frac1{2\pi i}\int_{(2)} 2^{s-2}\Gamma\bfrac{s+it}{2}\Gamma\bfrac{s-it}{2} y^{-s}\d s,
$$
which yields
\begin{equation}\label{eq:q_inverse_Mellin}
(\KL)^{-1}[\omega](y) = \frac{1}{4\pi^3i}\int_0^\infty \omega(t) \sinh(\pi t) t \int_{(2)} \Gamma\bfrac{s+it}{2}\Gamma\bfrac{s-it}{2}(\pi y)^{-s}\d s\ \d t.
\end{equation}
In order to handle the contribution to \eqref{eq:q_inverse_Mellin} from the gamma functions, we first prove two technical lemmas.

\begin{lem}\label{le:gamma_bound}
If $\alpha >0$, we have
\begin{equation}\label{eq:Stirling2}
\lvert \alpha +i\beta\rvert^{\alpha -\frac12} e^{-\alpha - \lvert \beta\rvert \frac\pi 2} \ll |\Gamma(\alpha+i\beta)| \ll \lvert \alpha +i\beta\rvert^{\alpha -\frac12} e^{- \lvert \beta \rvert \frac\pi 2} 
\end{equation}
with absolute implicit constants.
\end{lem}

\begin{proof}
We use Stirling's formula for positive real part (see, e.g., \cite[(5.112)]{IK}): if $\alpha>0$, then
\begin{equation}\label{eq:Stirling}
|\Gamma(\alpha+i\beta)| \asymp \lvert \alpha +i\beta\rvert^{\alpha -\frac12} e^{-\alpha - \beta \arg(\alpha +i\beta)}. 
\end{equation}
    Observe then that for any $\alpha >0$ and $\beta \in \R$
    \begin{align*}
       0\leq \beta \arg(\alpha +i\beta) = \lvert \beta \rvert \arctan \frac{\lvert\beta\rvert}{\alpha} \leq \lvert \beta\rvert \frac\pi2.
    \end{align*}
    The lower bound in \eqref{eq:Stirling2} follows.
    
    For the upper bound, we use $\arctan (t) +\arctan\bfrac 1t = \frac{\pi}{2}$ and write
    \begin{align*}
        -\beta \arg(\alpha +i\beta) = -\lvert \beta \rvert \Big(\frac\pi2 - \arctan \frac{\alpha}{\lvert\beta\rvert} \Big) \leq -\lvert \beta\rvert\frac\pi2 + \alpha,
    \end{align*}
     where the last inequality follows from the bound $\arctan (t) \leq t$ for $t >0$.  
\end{proof}

\begin{lem}\label{le:omegasinhGamma}
Fix $c>0$ and let $\omega$ be a non-trivial, even, holomorphic function in the strip $\{t\in\C: |\im(t)| < c\}$. Assume that for some $\delta>0$, $\omega$ satisfies the decay condition \begin{equation*}
    |\omega(u+iv)| \ll \exp\lz -|u|\lz\frac{\pi}{2}+\delta\pz\pz, \qquad \text{as $|u|\rightarrow\infty$, uniformly for $|v|< c$.}
    \end{equation*}
Then, for every $n\geq 0$ and $|v|< c$, we have the bound
    \begin{equation}\label{eq:bound_integrand}
    |\omega(u+iv)\sinh(\pi(u+iv))(u+iv)\Gamma(-n-v\pm iu)| \ll_c e^{-|u|\delta/2+n}.
    \end{equation}
\end{lem}

\begin{proof}
Let $\delta$ and $c$ be as in the statement and let $t = u + iv$ with $|v| < c$. Then, if $-n-v\geq 1/2,$ we must have $n\leq c$ and \eqref{eq:Stirling2} yields
$$
|\sinh(\pi(u+iv))\Gamma(-n-v+iu)|\ll_c e^{\frac{\pi}{2}|u|} (c+|u|)^{c}.
$$   
In the case $-n-v<1/2$, we use the reflection identity and rewrite $\sinh(z) = i\sin(-iz)$, to obtain
\begin{equation}\label{eq:sinh_gamma}
\sinh(\pi(u+iv))\Gamma(-n-v+iu) = \frac{i\pi (-1)^{n+1}}{\Gamma(1+n+v-iu)}.
\end{equation}
Using \eqref{eq:Stirling2} in the right-hand side of \eqref{eq:sinh_gamma}, we obtain
$$
|\sinh(\pi(u+iv))\Gamma(-n-v+iu)| \ll e^{n+|v|+\frac{\pi}{2}|u|}.
$$
Therefore for every $n\geq 0$ and $|v|< c$, we have the bound
\begin{equation*}
|\omega(u+iv)(u+iv)\sinh(\pi(u+iv))\Gamma(-n-v + iu)| \ll_c e^{-|u|\delta/2+n}.
\end{equation*}
Finally, by the identity $|\Gamma(-n-v + iu)|=|\Gamma(-n-v - iu)|$, the same bound holds with $\Gamma(-n-v + iu)$ replaced by $\Gamma(-n-v - iu)$.
\end{proof}

We will use the following expansion in order to understand the asymptotic properties of the inverse Kontorovich--Lebedev transform close to~$0$.

\begin{prp}\label{prop:InverseKL as Fourier}
Fix $c>0$ and let $\omega$ be a non-trivial, even, holomorphic function in the strip $\{t\in\C: |\im(t)| < c\}$. Assume that for some $\delta>0$, $\omega$ satisfies the decay condition \begin{equation*}
    |\omega(u+iv)| \ll \exp\lz -|u|\lz\frac{\pi}{2}+\delta\pz\pz, \qquad \text{as $|u|\rightarrow\infty$, uniformly for $|v|< c$.}
    \end{equation*}
Then its inverse Kontorovich--Lebedev transform equals
\begin{equation}\label{eq:q_power_series}
(\KL)^{-1}[\omega](y) =  \frac{1}{\pi^2} \sum_{n\geq 0} \frac{(-1)^n(\pi y)^{2n}} {n!}\mathcal F\big[ \omega(t) \sinh(\pi t) t\Gamma(-n+it)\big]\bfrac{\log(\pi y)}{2\pi},
\end{equation}
where $\mathcal F$ denotes the Fourier transform.
\end{prp}

\begin{proof}
Shifting the inner integral in \eqref{eq:q_inverse_Mellin} to 
$\re(s) = -(2K+1)$ where $K$ is an integer and collecting residues from the poles at $s=-2n\pm it$, we get
\begin{multline*}
(\KL)^{-1}[\omega](y) = \frac{1}{\pi^2}\int_0^\infty \omega(t) \sinh(\pi t) t \sum_{ 0 \leq n\leq K }\frac{(-1)^n}{n!}\lz \Gamma(-n+it)(\pi y)^{2n-it} +\Gamma(-n-it)(\pi y)^{2n+it} \pz \d t 
\\+ \frac{1}{4\pi^3i}\int_0^\infty \omega(t) \sinh(\pi t) t \int_{(-2K-1)} \Gamma\bfrac{s+it}{2}\Gamma\bfrac{s-it}{2}(\pi y)^{-s}\d s\ \d t.
\end{multline*}
Applying the reflection formula for the gamma functions and using Lemma \ref{le:gamma_bound}, we can show that the second term tends to zero as $K\rightarrow \infty,$ and obtain the identity
$$
(\KL)^{-1}[\omega](y) = \frac{1}{\pi^2} \sum_{n\geq 0} \frac{(-1)^n(\pi y)^{2n}}{n!}\int_0^\infty \omega(t) \sinh(\pi t) t \lz\Gamma(-n+it)(\pi y)^{-it} + \Gamma(-n-it)(\pi y)^{ it }\pz \d t,
$$
where the exchange of sum and integral is justified by~\eqref{eq:bound_integrand} and the Fubini--Tonelli theorem. Combining the last two parts of the integrand, we obtain
\begin{align*}
    \int_0^\infty \omega(t) \sinh(\pi t) t &\lz \Gamma(-n+it)(\pi y)^{-it} + \Gamma(-n-it)(\pi y)^{ it }\pz \d t \\
&= \int_{-\infty}^\infty \omega(t) \sinh(\pi t) t (\pi y)^{-it} \Gamma(-n+it) \d t \\
&= \mathcal F\big[ \omega(t) \sinh(\pi t) t\Gamma(-n+it)\big]\bfrac{\log(\pi y)}{2\pi},
\end{align*}
as desired.    
\end{proof}

By Proposition~\ref{prop:InverseKL as Fourier}, we have essentially reduced the proof of a polynomially-fast decay of $(\KL)^{-1}(\omega)$ as $y\rightarrow 0^+$, to proving an exponentially-fast decay of the Fourier transform at $-\infty$. 

\begin{prp}\label{prop:qbound}
Fix $c>0$ and let $\omega$ be a non-trivial, even, holomorphic function in the strip $\{t\in\C: |\im(t)|<c\}$. Assume that for some $\delta>0$, $\omega$ satisfies the decay condition \begin{equation*}
    |\omega(u+iv)| \ll \exp\lz -|u|\lz\frac{\pi}{2}+\delta\pz\pz, \qquad \text{as $|u|\rightarrow\infty$, uniformly for $|v|< c$.}
    \end{equation*}
   Then, for any $0 < \varepsilon <c$, we have
    $$\big|(\KL)^{-1}[\omega](y)\big|\ll_{c, \varepsilon} y^{c-\varepsilon}, \qquad \text{for } 0 < y < 1,$$
     and
    $$
    \big|(\KL)^{-1}[\omega](y)\big|\ll_\delta y^{-2}, \qquad \text{for } y\geq 1.
    $$
\end{prp}

\begin{proof}
    First we prove the decay as $y\to 0^+$. Let $\delta$ and $c$ be as in the statement and 
    recall from Lemma \ref{le:omegasinhGamma} that for every $n\geq 0$ and $|v|< c$, we have the bound
    \begin{equation*}
    |\omega(u+iv)\sinh(\pi(u+iv))(u+iv)\Gamma(-n-v+iu)| \ll_c e^{-|u|\delta/2+n}.
    \end{equation*}
    Therefore, by \cite[Theorem 2.1 of Chapter 4]{SteSha03} (where we note that their implied constants $A$ and $B$ can be chosen to be equal), we have
    $$
    \big|\mathcal F\big[ \omega(t) \sinh(\pi t) t\Gamma(-n+it)\big](\xi)\big|\ll_c
    e^{n-2\pi  a|\xi|}
    $$
    for any $0\leq a <c$, and hence, by Proposition~\ref{prop:InverseKL as Fourier}, for any $0<y<1$,
    $$
    \big|(\KL)^{-1}[\omega](y)\big| \ll_c \sum_{n\geq 0} \frac{(e\pi^2 y^2)^{n}}{n!} \exp\lz- a \left|\log(\pi y)\right|\pz \ll_a y^{a}.
    $$

    It remains to prove the decay as $y\to\infty.$ Here, we use \eqref{eq:q_inverse_Mellin} and bound the gamma functions using Lemma \ref{le:gamma_bound}. We obtain
    $$
    \big|(\KL)^{-1}[\omega](y)\big| \ll \frac{1}{y^2}\int_{0}^\infty t e^{-\delta t+\frac{\pi}{2} t} \int_{-\infty}^{\infty}(1+t+|u|)e^{-\frac{\pi}{4}(|u-t|+|u+t|)} \d u \d t.
    $$ 
Finally, the double integral is convergent as can be seen by splitting the inner integral at $u=-t, t$.
\end{proof}

\subsection{Decay of the geometric transform}

For our application of the Kuznetsov formula, it is crucial to control the size of the geometric transform $\mathcal J_q(u)$ as $u\to 0$. In this section, we show that for nice test functions $q$, the integral transform $\mathcal J_q(u)$ decays rapidly as $u\to 0$. 

\begin{prp}\label{prp:JqA_decay} 
Let $a>0$ and let $q: \R^+ \to \C$ be a non-trivial smooth function satisfying
    $$|q(y)|\ll_a y^a, \qquad \text{for $0 <y <1$,}$$
     and
    $$
    |q(y)|\ll y^{-2}, \qquad \text{for $y\geq 1$.}
    $$
Then, for $0<u\leq\frac12$, we have $\mc J_q(u) \ll_{a,q} u^{2a} \log(u^{-1})$.
\end{prp}

\begin{proof}
Bounding the oscillatory factor in $\mc J_q(u)$ trivially, we get
\begin{equation}\label{eq:JqA_bound}
\mc J_q(u) \ll \int_0^\infty \vb{q(uy)} \int_\R \vb{q\rb{\frac u{y(x^2+1)}}} \frac{\d x}{\sqrt{x^2+1}} \frac{\d y}y.
\end{equation}
We split the inner integral according to the size of the argument and obtain
\begin{multline*}
\int_\R \vb{q\rb{\frac u{y(x^2+1)}}} \frac{\d x}{\sqrt{x^2+1}}\\
\ll_a \begin{cases} \displaystyle \int_0^{\sqrt{u/y-1}} \frac{y^2(x^2+1)^{\frac32}}{u^2} \d x + \int_{\sqrt{u/y-1}}^\infty \rb{\frac u{y(x^2+1)}}^a \frac{\d x}{\sqrt{x^2+1}} & \text{ if } y < u,\\ \displaystyle \int_0^\infty \rb{\frac u{y(x^2+1)}}^a \frac{\d x}{\sqrt{x^2+1}} & \text{ if } y\ge u.\end{cases}
\end{multline*}
When $y\ge u$, it is easily seen that 
\[
\int_0^\infty \rb{\frac u{y(x^2+1)}}^a \frac{\d x}{\sqrt{x^2+1}} \ll_a \rb{\frac uy}^a.
\]
On the other hand, if $y< u$, we find that
\[
\int_{\sqrt{u/y-1}}^\infty \rb{\frac u{y(x^2+1)}}^a \frac{\d x}{\sqrt{x^2+1}} \ll_a 1,
\]
and
\[\int_0^{\sqrt{u/y-1}} \frac{y^2(x^2+1)^{\frac32}}{u^2} \d x \ll \frac{y^2}{u^2} \int_0^{\sqrt{u/y-1}} (x^3 +1) \d x \ll 1, \]
so we conclude that
\[
\int_\R \vb{q\rb{\frac u{y(x^2+1)}}} \frac{\d x}{\sqrt{x^2+1}} \ll_a \begin{cases} 1 & \text{ if } y< u,\\ \rb{\frac uy}^a & \text{ if } y\ge u.\end{cases}
\]

Finally, we split the integral over $y$ in \eqref{eq:JqA_bound} into three parts: $0<y<u$, $u\leq y<u^{-1}$ and $u^{-1}\leq y <\infty$. The first part is bounded by
\[
 \int_0^u \vb{q(uy)} \frac{\d y}y \ll_a \int_0^u (uy)^a  \frac{\d y}y \ll_a u^{2a},
\]
while the second and third parts are respectively bounded by
\[\begin{aligned}
 \int_u^{u^{-1}} \vb{q(uy)} \rb{\frac uy}^a \frac{\d y}y &\ll_a  \int_u^{u^{-1}} (uy)^a \rb{\frac uy}^a \frac{\d y}y \ll u^{2a} \log (u^{-1}), \\
 \int_{u^{-1}}^\infty \vb{q(uy)} \rb{\frac uy}^a \frac{\d y}y &\ll u^{a-2} \int_{u^{-1}}^\infty   \frac{\d y}{y^{a+3}} \ll_a u^{2a}.
 \end{aligned}
\] 
 Combining these three parts yields the proposition.
\end{proof}

\section{Proofs of the main theorems}\label{sec:proofs}

In this short section, we combine the above results and establish Theorems \ref{thm:main} and \ref{thm:technical}.

\begin{proof}[Proof of Theorem \ref{thm:technical}]
    Fix $c>\frac14$ and let $\omega$ be a non-trivial, even, holomorphic function in the strip $\{t\in\C: |\im(t)| < c\}$ satisfying condition \eqref{eq:introconditions} for some $\delta>0$. We define $q$ to be the Kontorovich--Lebedev inverse of $\omega$ and recall that \cite{Gom92} implies $\omega=\omega_q$. Then, 
    Proposition \ref{prop:qbound} gives the bounds 
    $$|q(y)|\ll_{c, \varepsilon} y^{c-\varepsilon}, \qquad \text{for } 0 < y < 1 \text{ and } 0 < \varepsilon <c,$$
    and
    $$
    |q(y)|\ll_\delta y^{-2}, \qquad \text{for } y\geq 1.
    $$
    Next, we apply Proposition \ref{prp:JqA_decay} to obtain the bound 
    $$\mc J_q(u) \ll_{c,\varepsilon} u^{2c - \varepsilon} \qquad \text{ for } 0<u\leq\frac12 \text{ and }  0<\varepsilon < 2c - \frac12.$$
    Finally, by Proposition \ref{prop:supportJ} we obtain the estimate
    $$
    \mathcal D^*(\phi,\omega;N) = \widehat \phi(0) + \frac{\phi(0)}{2}+O\bfrac {1}{\log N}
    $$ for any even Schwartz function $\phi$ with $\supp(\widehat \phi) \subset \lz -2+\frac{1}{1+2c - \varepsilon}, 2-\frac{1}{1+2c - \varepsilon}\pz.$ The theorem follows since the above holds for any sufficiently small $\varepsilon$.
\end{proof}

\begin{proof}[Proof of Theorem \ref{thm:main}]
Let $\phi$ be an even Schwartz function with $\sigma=\sup(\supp(\widehat{\phi}))<2$. Choosing $$c>\max\lz\frac14,\frac1{4-2\sigma}-\frac12\pz,$$ we can immediately apply Theorem \ref{thm:technical} to conclude our result.   
\end{proof}

\bibliographystyle{alpha}
\bibliography{bibliography}

\end{document}